\documentclass[a4paper,12pt,reqno]{amsart}
\usepackage{amsmath,amsfonts,amssymb,amsthm,enumerate,multicol}
\usepackage{tikz,graphicx}
\usepackage{stackengine}
\usepackage{hyperref}
\usepackage{caption,enumitem,wasysym}
\usepackage{amsmath,amssymb}
\usepackage{cleveref}
\usepackage{mathrsfs}
\usepackage{physics}
\usepackage{subcaption}
\usepackage{float}
\usepackage{epstopdf}
\usepackage{graphics,graphicx}
\usepackage{stackengine}
\usepackage{bigints}
\usepackage{geometry}
\usepackage{epsfig}
\usepackage{caption,subcaption}
\usepackage[utf8]{inputenc}
\usepackage{lmodern}
\usepackage[T1]{fontenc}
\usepackage{mathtools}
\usepackage{array}
\usepackage{booktabs}
\usepackage{multirow}
\usepackage{lastpage}
\usepackage{fancyhdr}
\usepackage{pifont}
\usepackage{geometry}
\usepackage{mathtools}
\usepackage{ragged2e}
\usepackage[super]{nth}
\usepackage{float}
\usepackage{float,wrapfig}
\usepackage[labelsep=space]{caption}
\usepackage[font=footnotesize]{caption}
\usepackage{xcolor}
\newtheorem{lemma}{Lemma}
\newtheorem{proposition}{Proposition}[section]
\newtheorem{theorem}{Theorem}[section]
\newtheorem{definition}{Definition}[section]
\newtheorem{example}{Example}[section]
\newtheorem{corollary}{Corollary}[section]

\newtheorem{remark}{Remark}[section]
\newtheorem{note}{Note}[section]

\numberwithin{equation}{section}
\makeatletter
\renewcommand\subsection{\@startsection{subsection}{2}%
	{\z@}
	{.7\linespacing\@plus\linespacing}
	{.5\linespacing}
	{\normalfont\bfseries}}
\makeatother

\title{A Class of Fractional Orthogonal Quasi-Polynomials related to the Prabhakar Integral}
\author{Rabab Beirkdar\textsuperscript{1}}
\address{\textsuperscript{1} Department of Mathematics\\ Indian Institute of Technology, Roorkee-247667, Uttarakhand, India}
\email{rabab\_ab@ma.iitr.ac.in, rababbeirkdar@gmail.com}
\author[A. Swaminathan]{A. Swaminathan\textsuperscript{2}}
\address{\textsuperscript{2}Department of Mathematics\\ Indian Institute of Technology, Roorkee-247667, Uttarakhand, India}
\email{a.swaminathan@ma.iitr.ac.in, mathswami@gmail.com}
\allowdisplaybreaks
\bigskip

\begin{document}
\begin{abstract}
In this manuscript, a class of quasi-polynomials orthogonal with respect to the Prabhakar fractional integral operator is constructed. A Gaussian quadrature formula with maximal degree of precision for this integral operator is derived. This integral operator reduces to the well-known Riemann-Liouville construction under certain parametric restriction. For the same parameter and another parameter that decides the weight of the kernel related to the Mittag-Leffler function in the integrand have monotonic behaviour while discussing the zeros and quadrature nodes under the positivity conditions on the kernel. Numerical examples are given to illustrate the accuracy of the quadrature method.
\end{abstract}
	\maketitle
	\markboth{Rabab Beirkdar and A. Swaminathan}{}
	\section{introduction and preliminaries}\label{introdu}
Classical local models often fail to capture memory, heredity, or anomalous behavior in real-world phenomena. These limitations pushed the development of fractional calculus as a framework for nonlocal modeling \cite{A. Kilbas_2006_ Theory and applications of fractional differential equations,I. Podlubny_1999_Fractional differential equations}, with applications to viscoelasticity, anomalous diffusion, and control theory \cite{R.L.Magin_2003_ Fractional Calculus in Bioengineering,J.Sabatier_2007_Advances in Fractional Calculus Theoretical Developments}. Among the several different definitions of fractional integral and derivative operator, the classical and most commonly used operator is the Riemann--Liouville integral of order $\mu>0$,
\begin{align*}
	{}^{RL}I^{\mu}_{0+}f(t)=\frac{1}{\Gamma(\mu)}\int_{0}^{t}(t-\tau)^{\mu-1}f(\tau)\,d\tau,
	\qquad t>0 .
\end{align*}
Admitting a three-parameter Mittag-Leffler function in its kernel gives the
Prabhakar fractional integral \cite{Prabhakar_1971_A singular integral equation with a generalized Mittag Leffler}. It may be noted that, for practical purposes, we consider only real parameters.
 \begin{definition}\label{fractional prabhakar integral}
Let $\rho,\mu,\gamma,\omega\in\mathbb{C}$ with $\operatorname{Re}(\rho)>0$ and $\operatorname{Re}(\mu)>0$. For $f\in L^{1}(0,b)$, the Prabhakar fractional integral is
\begin{align*}
	I^{\gamma}_{\rho,\mu,\omega;0^+}f(t)=\int_0^t (t-\tau)^{\mu-1}E^{\gamma}_{\rho,\mu}\big(\omega(t-\tau)^{\rho}\big)f(\tau)\,d\tau,\qquad 0<t<b,
\end{align*}
where $E^{\gamma}_{\rho,\mu}$ is the three-parameter Mittag-Leffler function
	\begin{align*}
		E^{\gamma}_{\rho,\mu}(z)=\sum_{k=0}^{\infty}\frac{(\gamma)_k}{k!\,\Gamma(\rho k+\mu)}\,z^{k},\qquad z\in\mathbb{C},
	\end{align*}
where $(\gamma)_k$ is the Pochhammer symbol. Since $(0)_k=0$ for $k\ge 1$, we have $E^{0}_{\rho,\mu}(z)=1/\Gamma(\mu)$, leading to $	I^{\gamma}_{\rho,\mu,\omega;0^+}={}^{RL}I^{\mu}_{0+}$.
\end{definition}
The Prabhakar kernel describes Havriliak--Negami relaxation in dielectrics and appears in models of anomalous diffusion \cite{R. Garra_2014_Hilfer-Prabhakar derivatives and some applications,A. Giusti_2020_A practical guide to Prabhakar fractional calculus}. It is also the building block of the Hilfer--Prabhakar derivative \cite{R. Garra_2014_Hilfer-Prabhakar derivatives and some applications}.

The Prabhakar integral is more challenging to evaluate numerically than the Riemann--Liouville integral. Its kernel contains the three-parameter Mittag-Leffler function, which must itself be computed numerically \cite{A. Giusti_2020_A practical guide to Prabhakar fractional calculus,F.Mainardi_2015_On complete monotonicity of the Prabhakar function}, and the functions met in fractional problems are usually series in $t^{s}$ with non-integer $s$, so they are not smooth at $t=0$. Existing schemes for Prabhakar operators, such as product integration \cite{R. Garrappa_2017_ Fractional Prabhakar derivative and applications} and L2-$1_\sigma$ type formulas \cite{A. Singh_2024_On new approximations of Caputo-Prabhakar fractional derivative}, work on a grid and converge only algebraically. This raises the question of whether the Prabhakar integral has a Gaussian quadrature, built from non-classical orthogonal functions adapted to its kernel, that converges much faster.

For the Riemann--Liouville integral the answer is known. In \cite{Rapaic_2014_ novel class of fractionally orthogonal quasi-polynomials} quasi-polynomials were constructed to be orthogonal with respect to the Riemann--Liouville fractional integral and their zeros were used as the nodes of a Gaussian rule. \cite{G.V. Milovanovic_2021_Some orthogonal polynomials on} computed the rules effectively from the moments by employing the Chebyshev algorithm and the Jacobi matrix.

In this work we construct quasi-polynomials orthogonal with respect to the Prabhakar integral and the associated Gaussian quadrature, and recover the Riemann--Liouville construction of \cite{G.V. Milovanovic_2021_Some orthogonal polynomials on, Rapaic_2014_ novel class of fractionally orthogonal quasi-polynomials} as a special case.

\noindent{\textbf{\textcolor{black}{Organization.}}}
The paper is organized as follows. Section~\ref{Prabhakar quasi-polynomials and the associated Gaussian quadrature} recalls Hermite quasi-polynomial interpolation and uses it to derive the Hermitian quadrature rule and Gaussian quadrature rule for the Prabhakar integral. Section~\ref{Existence of the Prabhakar-orthogonal family and the Gaussian quadrature} proves the existence of the Prabhakar-orthogonal quasi-polynomials, locates their zeros, and gives the Gaussian quadrature rule together with its error estimates. Section \ref{Dependence of the nodes on the Prabhakar parameters gamma and omega} proves that the zeros of the Prabhakar-orthogonal quasi-polynomials are monotone in $\gamma$ and $\omega$, and compares the resulting nodes with those of the Riemann–Liouville case. Section~\ref{The Computation and Numerical Examples} describes the procedure by which the nodes and weights are computed and supports the analysis through the illustration of two numerical examples.
\section{Prabhakar quasi-polynomials and the associated Gaussian quadrature} \label{Prabhakar quasi-polynomials and the associated Gaussian quadrature}
We recall the Hermite quasi-polynomial interpolation framework of \cite{Rapaic_2014_ novel class of fractionally orthogonal quasi-polynomials}, which carries the unchanged nodes and the same for the Prabhakar setting is considered.
Given nodes $0<t_0 < \cdots < t_n \leq T$ and $f_i = f(t_i)$, $g_i = f'(t_i)$, define the auxiliary quasi-polynomial
\begin{align*}
\ell_{i,s}(t) = \prod_{\substack{j=0 \\ j \neq i}}^{n} \frac{t^s - t_j^s}{t_i^s- t_j^s}, \quad s>0,
\end{align*}
which vanishes at all nodes except $t_i$. From this, the Hermite basis functions are
\begin{align*}
	u_{i,s}(t) &= \left[1 - 2\left(t^s - t_i^s\right)\frac{\ell_{i,s}'(t_i)}{s t_i^{s-1}}\right] \ell_{i,s}(t)^2 \quad and \quad
	v_{i,s}(t) = \frac{t^s - t_i^s}{s t_i^{s-1}}\,\ell_{i,s}(t)^2,
\end{align*}
which reproduce function values and derivatives at the nodes,
\begin{align*}
	u_{i,s}(t_j) = \delta_{ij}, \qquad u_{i,s}'(t_j) = 0, \qquad
	v_{i,s}(t_j) = 0, \qquad v_{i,s}'(t_j) = \delta_{ij}.
\end{align*}
The interpolating Hermite $s$-polynomial is expressed as
\begin{align} \label{Hermitean quasi-polynomial}
	H_{n,s}(t) = \sum_{i=0}^{n} u_{i,s}(t)\, f_i + \sum_{i=0}^{n} v_{i,s}(t)\, g_i,
\end{align}
which is a $s$-quasi-polynomial of order $2n+1$.
With the error bound,
\begin{align} \label{error bound of Hermite interpolation}
\left|E^H_{n,s}(t)\right|=\left|f(t)-H_{n,s}(t)\right|
\leq
\frac{M}{(2n+2)!}
\prod_{i=0}^{n}
\left(t^s-t_i^s\right)^2,
\qquad t\in[0,T],
\end{align}
where the Prabhakar fractional integral operator is applied to $H_{n,s}$ to obtain the corresponding Hermitian Prabhakar quadrature.
\begin{definition} \label{definition of Hermitean quasi polynomial Prabhakar quadrature}Let $f$ and $f'$ be known at the distinct nodes
	$0<t_{0}<\cdots<t_{n}$, with $f_{i}=f(t_{i})$ and $g_{i}=f'(t_{i})$. Denote by $\Pi_{n,s}$ the linear space of $s$-quasi-polynomials $\sum_{k=0}^{n}a_{k}t^{ks}$ of order at most $n$.
	A quadrature formula
\begin{align}\label{Hermitean quasi polynomial Prabhakar quadrature}
		I^{\gamma}_{\rho,\mu,\omega}[f]
		\;\approx\;\sum_{i=0}^{n}\Big(A_{i,s}\,f_{i}+B_{i,s}\,g_{i}\Big)
	\end{align}
is called a Hermitian quasi-polynomial Prabhakar quadrature if it is exact whenever $f\in\Pi_{2n+1,s}$.
\end{definition}
Applying $I^{\gamma}_{\rho,\mu,\omega}$ to the Hermite interpolant $H_{n,s}$ of \eqref{Hermitean quasi-polynomial} and using linearity of the operator, the
coefficients in \eqref{Hermitean quasi polynomial Prabhakar quadrature} are forced to be
\begin{align}
	A_{i,s}=I^{\gamma}_{\rho,\mu,\omega}\!\left[u_{i,s}\right] \quad and \quad
	B_{i,s}=I^{\gamma}_{\rho,\mu,\omega}\!\left[v_{i,s}\right].
\end{align}
Exactness on $\Pi_{2n+1,s}$ is immediate from the uniqueness of the Hermite interpolant: if $f\in\Pi_{2n+1,s}$, then $H_{n,s}=f$, so the operator is applied to $f$ itself and no error is committed.
\begin{theorem}
Let $E_{n,s}$ denote the error committed by \eqref{error bound of Hermite interpolation} to evaluate the Prabhakar fractional integral of orders $\gamma,\rho,\mu,\omega$. Then
\begin{align} \label{error bound of Hermite prabhkar interpolation}
		\left|E_{n,s}\right|
		\;\le\;\frac{M}{(2n+2)!}\;
		I^{\gamma}_{\rho,\mu,\omega}\!
		\left[\prod_{i=0}^{n}\left(t^{s}-t_{i}^{s}\right)^{2}\right].
	\end{align}
\end{theorem}
\begin{proof}
By linearity, the quadrature error is the Prabhakar integral of the interpolation error, given by
\begin{align*}
	E_{n,s}
	=I^{\gamma}_{\rho,\mu,\omega}\!\left[f-H_{n,s}\right].
\end{align*}
Since the kernel of $I^{\gamma}_{\rho,\mu,\omega}$ is non-negative by assumption, the operator is monotone, so applying it to the error bound valid for every $t$ for $H_{n,s}$ gives~\eqref{error bound of Hermite prabhkar interpolation}.
\end{proof}
Next, will find the associated Gaussian quadrature of the quasi-polynomial Prabhakar quadrature.
The formula~\eqref{Hermitean quasi polynomial Prabhakar quadrature} requires derivative data at every node, following
the classical strategy, and we remove this requirement by selecting the nodes so that
all coefficients multiplying derivative values vanish. Suppose that
\begin{align} \label{Hermitean derivative part equal to zero}
	B_{i,s}
	=I^{\gamma}_{\rho,\mu,\omega}\!\left[v_{i,s}\right]
	=I^{\gamma}_{\rho,\mu,\omega}\!\left[
	\frac{t^{s}-t_{i}^{s}}{st_{i}^{s-1}}\;\ell_{i,s}(t)^{2}
	\right]=0,
	\qquad i\in\{0,\dots,n\}.
\end{align}
Then~\eqref{Hermitean quasi polynomial Prabhakar quadrature} reduces to the derivative-free formula
\begin{align}\label{eqn: Gaussian quasi-poly Prabhakar quadrature}
	I^{\gamma}_{\rho,\mu,\omega}[f]
	\;\approx\;\sum_{i=0}^{n}A_{i,s}\,f\!\left(t_{i,s}\right).
\end{align}
We call \eqref{eqn: Gaussian quasi-poly Prabhakar quadrature} as Gaussian quasi-polynomial Prabhakar quadrature. It may be noted that \eqref{eqn: Gaussian quasi-poly Prabhakar quadrature} employs only $n+1$ function evaluations. However, by Definition \ref{definition of Hermitean quasi polynomial Prabhakar quadrature} it remains exact on $\Pi_{2n+1,s}$. It may also be noted that the Condition~\eqref{Hermitean derivative part equal to zero} forces the Gaussian nodes to be zeros of a special class of $s$-quasi-polynomials orthogonal to the Prabhakar fractional integral operator. In the next Section, we continue further study on these Prabhakar-orthogonal quasi-polynomials.

\section{Existence of the Prabhakar-orthogonal family and the Gaussian quadrature} \label{Existence of the Prabhakar-orthogonal family and the Gaussian quadrature}
Throughout this section, let $\rho,\mu,s>0$ and $\gamma,\omega\in\mathbb{R}$, $t>0$ and set $\omega_t=\omega t^{\rho}$. For the existence and Gaussian quadrature results below, we assume that the kernel
\begin{align*}
	K_t(u)=(1-u)^{\mu-1}E^{\gamma}_{\rho,\mu}\big(\omega_t(1-u)^{\rho}\big),\qquad u\in(0,1),
\end{align*}
is positive almost everywhere on $(0,1)$, Proposition \ref{Conditions of the positive weight} gives sufficient conditions for this.
The substitution $\tau=tu$ in Definition \ref{fractional prabhakar integral} gives
\begin{align*}
I^{\gamma}_{\rho,\mu,\omega}f(t)=t^{\mu}\int_0^1 K_t(u)\,f(tu)\,du.
\end{align*}
Thus the kernel $K_t$ on the interval $(0,1)$ depends on $t$ only through $\omega_t$.
\begin{definition}
A family $\{P^{[t]}_{n,s}\}_{n\ge0}$ of real $s$-quasi-polynomials, with $P^{[t]}_{n,s}$ of order $n$, is called \emph{Prabhakar-orthogonal at $t$} if
\begin{align}\label{Prabhakar fractional orthogonality}
		\Big(I^{\gamma}_{\rho,\mu,\omega}\big[P^{[t]}_{n,s}P^{[t]}_{m,s}\big]\Big)(t)=0,\qquad n\ne m.
	\end{align}
\end{definition}
\noindent To describe the dependence on $t$, write
\begin{align} \label{Prabhakar quasi polynomial}
	P^{[t]}_{n,s}(\tau)=\pi_n\!\left(\left(\frac{\tau}{t}\right)^{s};\omega_t\right),
\end{align}
where $\pi_n(\,\cdot\,;\omega_t)$ is a polynomial of degree $n$, normalized to be monic in its first argument. Substituting $\tau=tu$ and dividing by $t^{\mu}>0$, condition \eqref{Prabhakar fractional orthogonality} becomes
\begin{align} \label{full form of Prabhakar fractional orthogonality}
	\int_0^1 \pi_n(u^{s};\omega_t)\,\pi_m(u^{s};\omega_t)\,K_t(u)\,du=0,\qquad n\ne m.
\end{align}
For fixed $\rho,\mu,\gamma$ and $s$, the positivity of $K_t$ ensures that the monic polynomials $\pi_n(\,\cdot\,;\omega_t)$ are uniquely determined by \eqref{full form of Prabhakar fractional orthogonality}. Their dependence on $t$ therefore occurs only through $\omega_t$, while the quasi-polynomials $P^{[t]}_{n,s}$ also depend on $t$ through the rescaling $\tau/t$ in \eqref{Prabhakar quasi polynomial}.
\begin{remark}
 If $\gamma=0$ or $\omega=0$, then
\begin{align*}
	E^{0}_{\rho,\mu}(z)=\frac{1}{\Gamma(\mu)},\qquad E^{\gamma}_{\rho,\mu}(0)=\frac{1}{\Gamma(\mu)}.
\end{align*}
Thus \eqref{full form of Prabhakar fractional orthogonality} reduces to
\begin{align*}
	\frac{1}{\Gamma(\mu)}\int_0^1 \pi_n(u^{s})\,\pi_m(u^{s})\,(1-u)^{\mu-1}\,du=0,\qquad n\ne m,
\end{align*}
which is the Riemann--Liouville orthogonality condition of \cite{Rapaic_2014_ novel class of fractionally orthogonal quasi-polynomials}. In these cases the normalized polynomials $\pi_n$ are independent of $t$, while $P^{[t]}_{n,s}$ keeps the dependence coming from $\tau/t$.
\end{remark}
    Now in the next result we will show the existence of the proposed $s$-quasi polynomial.
\begin{lemma}\cite{Chihara_1978_ An introduction to orthogonal polynomials}
	\label{classical_existence}
	Let $-\infty<a<b<\infty$, and let $p\in L^1(a,b)$ be a real-valued
	function such that $p(x)\geq 0$. Then
\begin{align*}
		\langle f,g\rangle_p=\int_a^b p(x)f(x)g(x)\,dx
\end{align*}
	defines a positive-definite inner product on the space of real
	polynomials. Consequently, there exists a unique sequence
	$\{\pi_n\}_{n\geq0}$ of monic orthogonal polynomials, satisfying the
	three-term recurrence $\pi_{-1}(x)=0$, $\pi_0(x)=1$, and
	\begin{align*}
		\pi_{n+1}(x)=(x-a_n)\pi_n(x)-b_n\pi_{n-1}(x),\qquad n\geq0,
	\end{align*}
	where $a_n=\langle x\pi_n,\pi_n\rangle_p/h_n$, $h_n=\langle\pi_n,\pi_n\rangle_p$, $b_0=0$, and $b_n=h_n/h_{n-1}>0$ for $n\geq1$.
\end{lemma}
\begin{proposition}\label{Conditions of the positive weight}
Let $s>0$, and suppose that one of the following conditions holds:
\begin{enumerate}
\item[\textup{(i)}] $\rho>0$, $\mu>0$, $\gamma\ge 0$ and $\omega\ge 0$;
\item[\textup{(ii)}] $0<\rho\le 1$, $0<\rho\gamma\le\mu\le 1$ and $\omega<0$.
\end{enumerate}
Then the weight \eqref{Prabhkar weight function} is positive and integrable on $(0,1)$.
Consequently,
\begin{align*}
\langle p,q\rangle_w=\int_0^1 p(x)\,q(x)\,w_{\gamma,\rho,\mu,\omega;s}(x)\,dx
\end{align*}
is a positive-definite inner product on the space of real polynomials.
\end{proposition}

\begin{theorem} 
	There exists a family of $s$-quasi-polynomials $P^{[t]}_{n,s}(t)=P^{[t]}_n(t^s)$ satisfying the Prabhakar-orthogonality condition \eqref{Prabhakar fractional orthogonality}. These quasi-polynomials can be obtained recursively by means of Lemma~\ref{classical_existence}, with weight function
	\begin{align}	\label{Prabhkar weight function}
		w_\gamma(x)=\frac{1}{s}\,x^{\frac1s-1}
		\left(1-x^{\frac1s}\right)^{\mu-1}
		E^{\gamma}_{\rho,\mu}\!\left(\omega t^\rho\left(1-x^{\frac1s}\right)^{\rho}\right),
		\qquad x\in(0,1).
	\end{align}
\end{theorem}
\begin{proof}
The Prabhakar-orthogonality condition, i.e. that $\{P_{n,s}\}$ is orthogonal with respect to $I^{\gamma}_{\rho,\mu,\omega}$, reads explicitly
\begin{align*}
	\int_0^1 P_n(\tau^s)\,P_m(\tau^s)\,(1-\tau)^{\mu-1}E^{\gamma}_{\rho,\mu}\!\left(\omega t^\rho(1-\tau)^\rho\right)d\tau=0,\qquad m\neq n.
\end{align*}
By substituting $x=\tau^s$, one obtains
\begin{align*}
		\int_0^1 P_n(x)\,P_m(x)\,w_\gamma(x)\,dx=0,\qquad m\neq n,
\end{align*}
with $w_\gamma$ given by \eqref{Prabhkar weight function}. This is precisely the classical orthogonality condition of Lemma~\ref{classical_existence}. $w_\gamma$ is non-negative and belongs to $L^1(0,1)$, so $P_n^{[t]}$ exists as a classical orthogonal polynomial by Lemma~\ref{classical_existence}.
\end{proof}

\begin{lemma} \cite{Chihara_1978_ An introduction to orthogonal polynomials} \label{real_simple_roots}
All roots of a monic polynomial belonging to an orthogonal family with respect to a positive-definite weight on $(0,1)$ are real, simple, and lie in $(0,1)$.
\end{lemma}
\begin{theorem}
Each Prabhakar-orthogonal quasi-polynomial $P^{[t]}_k(t^s)$ has exactly $k$ real roots, each of which is simple and lies in $(0,1)$.
\end{theorem}
\begin{proof}
Since $P^{(\gamma,\rho,\mu,\omega)}_k(x)$ is a classical orthogonal polynomial with respect to $w_\gamma$, Lemma~\ref{real_simple_roots} shows that all of its roots are real, simple, and lie in $(0,1)$. The claim now follows by noting that $x=t^s$ maps $(0,1)$ bijectively onto itself.
\end{proof}
\begin{lemma} \label{Prabhakar fractional integral for polynomial}
	Let \(c>-1\). Then, for every \(t>0\),
	\begin{align} \label{Prabhkar integral of polynomial}
		\left(I_{\rho,\mu,\omega}^{\gamma}[\tau^c]\right)(t)
		=
		\Gamma(c+1)t^{\mu+c}
		E_{\rho,\mu+c+1}^{\gamma}\left(\omega t^\rho\right).
	\end{align}
\end{lemma}
\begin{proof}
	From \cite{A. Kilbas_2004_Generalized Mittag-Leffler function} we have,
	\begin{align*}
		\left(
		I_{\rho,\mu,\omega;a^+}^{\gamma}
		\bigl[(\tau-a)^{\beta-1}\bigr]
		\right)(t)
		&=
		\int_a^t
		(t-z)^{\mu-1}
		E_{\rho,\mu}^{\gamma}
		\left(\omega(t-z)^\rho\right)
		(z-a)^{\beta-1}\,dz
		\\
		&=
		\Gamma(\beta)(t-a)^{\mu+\beta-1}
		E_{\rho,\mu+\beta}^{\gamma}
		\left(\omega(t-a)^\rho\right).
	\end{align*}
	Setting $a=0$ and $\beta-1=c$ gives \eqref{Prabhkar integral of polynomial}.
\end{proof}
\begin{definition}
under the conditions of Proposition \ref{Conditions of the positive weight}, for $t>0$, the substitution $\tau=t\,x^{1/s}$ gives
\begin{align} \label{prabhkar fractional integral with the interval (0,1)}
I^{\gamma}_{\rho,\mu,\omega}f(t)
	= \int_0^1 F(x;t)\,w(x;\omega_t)\,dx,
	\qquad F(x;t)=t^{\mu}f\bigl(t\,x^{\frac1s}\bigr),\quad \omega_t=\omega t^{\rho}.
\end{align}
By Lemma \ref{Prabhakar fractional integral for polynomial}, the moments are
\begin{align*}
	\mu_k(\omega)=\int_0^1 x^{k}\,w(x;\omega_t)\,dx=\Gamma(ks+1)\,E^{\gamma}_{\rho,\mu+ks+1}(\omega_t),
	\qquad k=0,1,\dots
\end{align*}
\end{definition}
Unlike the Riemann--Liouville case \cite{Rapaic_2014_ novel class of fractionally orthogonal quasi-polynomials}, the weight in \eqref{prabhkar fractional integral with the interval (0,1)} depends on
$t$ through $\omega_t$, so the quadrature nodes and weights below depend on $\omega_t$.
For $\gamma=0$ this dependence disappears and we recover the moment in Riemann–Liouville fractional integral case.
The next theorem gives the Gaussian rule for the weight $w(\cdot\,;\omega_t)$. Because this weight is positive and integrable, with known moments, the usual construction goes through, the nodes are the zeros of the degree-$n$ orthogonal polynomial, and the weights come from the Jacobi matrix.
\begin{theorem}\label{Gauss quadrature approximation}
For each $n\in\mathbb{N}$ and $t>0$ there exists a unique Gauss--Christoffel rule
\begin{align*}
		\int_0^1 \varphi(x)\,w(x;\omega_t)\,dx
		= \sum_{k=1}^{n} A_{n,k}\,\varphi(\xi_{n,k}) + R_n(\varphi;\omega_t),
\end{align*}
with $R_n(x^{j};\omega_t)=0$ for $j=0,\dots,2n-1$. The nodes $\xi_{n,k}=\xi_{n,k}(\omega_t)$ are the eigenvalues of the Jacobi matrix and lie in $(0,1)$, and the weights are $A_{n,k}>0$. Consequently
\begin{align*}
I^{\gamma}_{\rho,\mu,\omega}f(t)
		= t^{\mu}\sum_{k=1}^{n} A_{n,k}\,f\bigl(t\,\xi_{n,k}^{1/s}\bigr)
		+ R_n\bigl(F(\cdot\,;t);\omega_t\bigr),
\end{align*}
where the remainder vanishes for $f\in\Pi_{2n-1,s}$.
\end{theorem}
The following estimate follows from the exactness of the Gaussian rule and the positivity of its weights, see also \cite[Theorem~5.1.6]{Milovanovic_2008_Interpolation processes}. For $m\ge 0$, let $\mathbb{P}_m$ denote the space of real polynomials of degree at most $m$, and for $G\in C[0,1]$ let
\begin{align*}
	e_m(G)=\inf_{p\in\mathbb{P}_m}\|G-p\|_{\infty}
\end{align*}
be the error of best uniform approximation of $G$ by $\mathbb{P}_m$ on $[0,1]$.
\begin{corollary}
Under the assumptions of Theorem~\ref{Gauss quadrature approximation}, for $t>0$ and suppose that $	F(x;t)=t^{\mu}f\big(t\,x^{1/s}\big)$ belongs to $C[0,1]$ as a function of $x$. Let
\begin{align*}
		\mathcal{E}_{n,s}(f;t)=I^{\gamma}_{\rho,\mu,\omega}f(t)-t^{\mu}\sum_{k=1}^{n}A_{n,k}(\omega_t)\,f\big(t\,\xi_{n,k}(\omega_t)^{1/s}\big).
\end{align*}
	Then
\begin{align}
		\big|\mathcal{E}_{n,s}(f;t)\big|\le 2\,E^{\gamma}_{\rho,\mu+1}(\omega_t)\;e_{2n-1}\big(F(\,\cdot\,;t)\big).\label{Gauss best approximation}
\end{align}
In particular, $\mathcal{E}_{n,s}(f;t)\to 0$ as $n\to\infty$ for each fixed $t>0$.
\end{corollary}

\begin{proof}
	By the substitution $\tau=t\,x^{1/s}$,
\begin{align*}
\mathcal{E}_{n,s}(f;t)=\int_0^1 F(x;t)\,w(x;\omega_t)\,dx-\sum_{k=1}^{n}A_{n,k}(\omega_t)\,F\big(\xi_{n,k}(\omega_t);t\big).
\end{align*}
Let $p\in\mathbb{P}_{2n-1}$. The rule is exact for $p$, so we may subtract $p$ from $F$ in both the terms to get
\begin{align*}
\mathcal{E}_{n,s}(f;t)=\int_0^1\big[F(x;t)-p(x)\big]\,w(x;\omega_t)\,dx-\sum_{k=1}^{n}A_{n,k}(\omega_t)\big[F\big(\xi_{n,k}(\omega_t);t\big)-p\big(\xi_{n,k}(\omega_t)\big)\big].
\end{align*}
The weight $w(\,\cdot\,;\omega_t)$ and the coefficients $A_{n,k}(\omega_t)$ are positive, and exactness for the constants together gives
\begin{align*}
		\sum_{k=1}^{n}A_{n,k}(\omega_t)=\int_0^1 w(x;\omega_t)\,dx=E^{\gamma}_{\rho,\mu+1}(\omega_t).
\end{align*}
Hence each of the two terms is bounded by $E^{\gamma}_{\rho,\mu+1}(\omega_t)\,\|F(\,\cdot\,;t)-p\|_{\infty}$, and
\begin{align*}
		\big|\mathcal{E}_{n,s}(f;t)\big|\le 2\,E^{\gamma}_{\rho,\mu+1}(\omega_t)\,\|F(\,\cdot\,;t)-p\|_{\infty}.
\end{align*}
	Taking the infimum over $p\in\mathbb{P}_{2n-1}$ gives \eqref{Gauss best approximation}. Since $F(\,\cdot\,;t)$ is continuous on $[0,1]$, the Weierstrass approximation theorem guarantees that  $e_{2n-1}\big(F(\,\cdot\,;t)\big)\to 0$ as $n\to\infty$, which proves the last claim.
\end{proof}
\begin{remark}
	A Gauss--Kronrod extension of a Gaussian rule need not exist with real nodes and positive weights. Its Kronrod nodes are the zeros of the Stieltjes polynomial, which is orthogonal with respect to a sign-changing weight, so they can be real or complex in complex conjugate pairs, and in the latter case the corresponding weights are also complex conjugate \cite{D. Calvetti_1999_Computation of Gauss-Kronrod quadrature rules with non-positive weights}. This already happens for the classical weights. Real extensions with positive weights fail for the Laguerre and Hermite weights and for the Gegenbauer weights with $\lambda>3$ and Jacobi weights with $\min(\alpha,\beta)\ge0$, $\max(\alpha,\beta)>5/2$, the Stieltjes polynomial has non-real zeros for large $n$ \cite{Laurie_1996_Anti-Gaussian quadrature formulas,Mutavd_2022_Generalized averaged Gaussian formulas for certain weight functions, Notaris_2016_Gauss-Kronrod quadrature formulae}. We also computed the Gauss--Kronrod extension of our Gaussian rule for the Prabhakar weight $w(\,\cdot\,;\omega_t)$ in our examples. The resulting approximations were accurate, but the extension was not always real, for $n=5$ it has complex conjugate nodes, and some of its weights are negative.
\end{remark}
\section{Dependence of the nodes on the Prabhakar parameters $\gamma$ and $\omega$} \label{Dependence of the nodes on the Prabhakar parameters gamma and omega}
The nodes of the Gaussian rule are the zeros of the Prabhakar-orthogonal quasi-polynomial, so it is useful to see how they move when the kernel parameters change. By using Markov's theorem \cite{Markov_1886_Sur les racines de certaines equations} we study the Monotonicity of the zeros with respect to $\omega$ and $\gamma$.
\begin{lemma}[Markov's theorem] \cite{Markov_1886_Sur les racines de certaines equations} \label{Markov's theorem}
	Let $w(x,t)$ be positive and continuous for $a<x<b$, $t_1<t<t_2$.
	Suppose that $\partial w(x,t)/\partial t$ exists and is continuous, and that the integrals
	\begin{align*}
		\int_a^b x^k\,\frac{\partial w(x,t)}{\partial t}\,dx,\qquad k=0,1,\dots,2n-1,
	\end{align*}
	converge uniformly in every closed interval contained in $(t_1,t_2)$.
	If
	\begin{align*}
		\frac{1}{w(x,t)}\,\frac{\partial w(x,t)}{\partial t}= \frac{\partial}{\partial t} \log (w(x,t))
	\end{align*}
	is an increasing (decreasing) function of $x$ on $(a,b)$, then the zeros $x_{n,1}(t)<\dots<x_{n,n}(t)$ of $p_n(x,t)$ are increasing (decreasing) functions of $t$.
\end{lemma}

\begin{theorem}[Monotonicity of the zeros with respect to $\omega$ and $\gamma$] \label{Monotonicity of the zeros with respect to w and gamma}
	Let $t,s,\rho,\mu>0$ and $n\ge 1$. For $\omega\ge 0$ and $\gamma>0$, let $\pi_n(x;\omega_t,\gamma)$, $\omega_t=\omega t^{\rho}$, be the monic orthogonal polynomial of degree $n$ with respect to the weight \eqref{Prabhkar weight function}
	
	\begin{align*}
		w(x;\omega_t)=\frac{1}{s}\,x^{\frac{1}{s}-1}\left(1-x^{\frac{1}{s}}\right)^{\mu-1}
		E^{\gamma}_{\rho,\mu}\!\left(\omega t^{\rho}\left(1-x^{\frac{1}{s}}\right)^{\rho}\right),
		\qquad 0<x<1 .
	\end{align*}
Let $\{\xi_{n,k}(\omega_t,\gamma)\}_{k=1}^{n}$ denote the zeros of $\pi_n(x;\omega_t,\gamma)$. Then, for each $k=1,\ldots,n$, the following statements hold.
	\begin{enumerate}
		\item[{\rm{(i)}}] Dependence on $\omega$: For each fixed $\gamma>0$, the zeros $\xi_{n,k}(\omega_t,\gamma)$ are strictly decreasing in $\omega$ on $[0,\infty)$.
		\item[{\rm{(ii)}}] Dependence on $\gamma$: For each fixed $\omega>0$, the zeros $\xi_{n,k}(\omega_t,\gamma)$ are strictly decreasing in $\gamma$ on $(0,\infty)$.
		At $\omega=0$, the zeros are independent of $\gamma$.
	\end{enumerate}
	The same conclusions hold for the Gaussian quadrature nodes $t\,\xi_{n,k}(\omega_t,\gamma)^{1/s}$ of Theorem \ref{Gauss quadrature approximation} because $x\mapsto t\,x^{1/s}$ is strictly increasing.
\end{theorem}
\begin{proof}
	For part (i),
	we compute the logarithmic derivative of the weight with respect to $\omega$ only. Write
	\begin{align*}
		W(x)=B(x)\,F\bigl(\omega a(x)\bigr),\qquad
		a(x)=t^{\rho}\bigl(1-x^{1/s}\bigr)^{\rho},\qquad
		F(y)=E^{\gamma}_{\rho,\mu}(y),
	\end{align*}
	where 
\begin{align*}
B(x)=\frac{1}{s}x^{1/s-1}\bigl(1-x^{1/s}\bigr)^{\mu-1}.
\end{align*}
	Since $B(x)$ and $a(x)$ do not depend on $\omega$, the chain rule gives
	\begin{align*}
		H(x) =\frac{\partial}{\partial\omega}\log W(x)
		=a(x)\,\frac{F'\bigl(\omega a(x)\bigr)}{F\bigl(\omega a(x)\bigr)}
		=\frac{1}{\omega}\,M\bigl(\omega a(x)\bigr),\qquad \omega>0,
	\end{align*}
	where $M(y)=yF'(y)/F(y)$. Writing $F(y)=\sum_{k\ge0}c_ky^k$ with $c_k=\frac{(\gamma)_k}{k!\,\Gamma(\rho k+\mu)}>0$,
	we have $M(y)=\sum_k k\,q_k(y)$ with $q_k(y)=c_ky^k/F(y)$, and
	$M'(y)=\frac{1}{y}\sum_k (k-M(y))^2 q_k(y)>0$ for $y>0$.
	Since $a(x)$ is strictly decreasing and $M(y)$ is strictly increasing for $y>0$,
	the function $H(x)=\omega^{-1}M\bigl(\omega a(x)\bigr)$ is strictly decreasing in $x$ for each $\omega>0$. Hence, by Lemma \ref{Markov's theorem}, every zero $x_{n,j}(\omega)$ is strictly decreasing in $\omega$ on $(0,\infty)$. The zeros depend continuously on $\omega$,
	so the monotonicity extends to $[0,\infty)$.
	
	For part (ii), fix $\omega>0$. In the weight
	$W(x)=B(x)\,E^{\gamma}_{\rho,\mu}\bigl(y(x)\bigr)$ the term
	\begin{align*}
		y(x)=\omega t^{\rho}\bigl(1-x^{1/s}\bigr)^{\rho}
	\end{align*}
	does not depend on $\gamma$, whereas the coefficients
	$c_k(\gamma)=\frac{(\gamma)_k}{k!\,\Gamma(\rho k+\mu)}$ do. Since
	$(\gamma)_k=\gamma(\gamma+1)\cdots(\gamma+k-1)$, their logarithmic derivatives are
	\begin{align*}
		h_k(\gamma)=\frac{c_k'(\gamma)}{c_k(\gamma)}=\sum_{m=0}^{k-1}\frac{1}{\gamma+m}, \quad (k \ge 1), \qquad h_0 = 0.
	\end{align*}
	Clearly $h_{k+1}>h_k$ for every $k\ge0$. Therefore
	\begin{align*}
		\partial_\gamma\log W(x)=R\bigl(y(x)\bigr),\qquad
		R(y)=\frac{\sum_{k\ge0}h_kc_ky^k}{\sum_{k\ge0}c_ky^k}.
	\end{align*}
	For $y>0$ the quotient rule gives
	\begin{align*}
		R'(y)=\frac{\sum_{k>\ell\ge0}(k-\ell)(h_k-h_\ell)\,c_kc_\ell\,y^{k+\ell-1}}
		{\bigl(\sum_{k\ge0}c_ky^k\bigr)^2}>0,
	\end{align*}
	since every term in the numerator is positive. Because $\omega>0$, $y(x)$ is strictly decreasing on $(0,1)$, and hence $\partial_\gamma\log W(x)$ is strictly decreasing in $x$. By Lemma \ref{Markov's theorem}, each zero $x_{n,j}(\omega,\gamma)$ is strictly decreasing in $\gamma$ on $(0,\infty)$, and so is each node $t\,x_{n,j}(\omega,\gamma)^{1/s}$.
	If $\omega=0$, then $E^{\gamma}_{\rho,\mu}(0)=1/\Gamma(\mu)$, so that the weight, its zeros and the nodes do not depend on $\gamma$.
\end{proof}
\begin{corollary}[Comparison with the Riemann--Liouville nodes]
	Fix $t,s,\rho,\mu,\gamma>0$ and $n\ge1$. Let $\tau^{\mathrm{RL}}_{n,j}$, $j=1,\ldots,n$, be
	the zeros of the $s$-quasi-polynomial of order $n$ that is orthogonal with respect to the
	Riemann--Liouville fractional integral of order $\mu$ \cite{Rapaic_2014_ novel class of fractionally orthogonal quasi-polynomials}, and write
	$\tau^{\mathrm{RL}}_{n,j}=t\,\bigl(x^{\mathrm{RL}}_{n,j}\bigr)^{1/s}$. 

Then, for every
	$\omega>0$,
	\begin{align*}
		x_{n,j}(\omega,\gamma)<x^{\mathrm{RL}}_{n,j}
		\quad\text{and}\quad
		t\,x_{n,j}(\omega,\gamma)^{1/s}<\tau^{\mathrm{RL}}_{n,j},
		\qquad j=1,\ldots,n.
	\end{align*}
\end{corollary}
\begin{proof}
	At $\omega=0$ we have $E^{\gamma}_{\rho,\mu}(0)=1/\Gamma(\mu)$, and the orthogonality
	condition \eqref{full form of Prabhakar fractional orthogonality} reduces to the Riemann--Liouville orthogonality condition of \cite{Rapaic_2014_ novel class of fractionally orthogonal quasi-polynomials}.
	Hence the Prabhakar-orthogonal quasi-polynomials at $\omega=0$ coincide with the
	quasi-polynomials orthogonal with respect to the Riemann--Liouville integral, and
	$x_{n,j}(0,\gamma)=x^{\mathrm{RL}}_{n,j}$. 

By part~(i) of Theorem \ref{Monotonicity of the zeros with respect to w and gamma},
	each zero is strictly decreasing in $\omega$ on $[0,\infty)$, so
	$x_{n,j}(\omega,\gamma)<x_{n,j}(0,\gamma)=x^{\mathrm{RL}}_{n,j}$ for $\omega>0$.
	The inequality for the nodes follows because $x\mapsto t\,x^{1/s}$ is strictly increasing.
\end{proof}
\begin{remark}[Extension to negative $\omega$ near zero] \label{monoticity of zeros when w is negative} For fixed $t,s,\rho,\mu,\gamma>0$, there exists $\varepsilon>0$, such that $w(\,\cdot\,;\omega_t)$ is positive on $(0,1)$ for $-\varepsilon<\omega<0$. The monotonicity in part~(i) extends to the whole interval
	$(-\varepsilon,\infty)$.
\end{remark}
\begin{remark}
	By Remark~\ref{monoticity of zeros when w is negative}, the inequalities are reversed for $-\varepsilon<\omega<0$.
	Thus, near $\omega=0$, it may be observed that for $\omega>0$, the nodes for the Prabhakar integral lie to the left of the nodes of Riemann--Liouville integral and to the right for $\omega<0$. 
\end{remark}
\begin{table}[htb!]
	\centering
	\caption{Zeros $\xi_{5,k}(\omega_t)$ of the Prabhakar-orthogonal quasi-polynomial for
		$s=\rho=\mu=\gamma=1/2$ and $t=1$. The column $\omega=0$ gives the zeros of the
		quasi-polynomial orthogonal with respect to the Riemann--Liouville integral.}
	\begin{tabular}{c|cccccc}
		\hline
		$k$ & $\omega=0$ (RL) & $\omega=1/2$ & $\omega=1$ & $\omega=2$ & $\omega=3$ & $\omega=5$ \\
		\hline
		1 & 0.103947 & 0.101999 & 0.098677 & 0.087034 & 0.071577 & 0.044104 \\
		2 & 0.321900 & 0.315614 & 0.304943 & 0.267648 & 0.218742 & 0.134438 \\
		3 & 0.592564 & 0.582601 & 0.565918 & 0.504326 & 0.415258 & 0.255070 \\
		4 & 0.836757 & 0.828435 & 0.814928 & 0.759126 & 0.648968 & 0.400344 \\
		5 & 0.980877 & 0.978884 & 0.975827 & 0.962031 & 0.911222 & 0.579486 \\
		\hline
	\end{tabular}
\end{table}
\begin{table}[htb!]
	\centering
	\caption{Zeros $\xi_{5,k}$ of the Prabhakar-orthogonal quasi-polynomial for
		$s=\rho=\mu=1/2$, $\omega=2$ and $t=1$, for several values of $\gamma$.}
	\begin{tabular}{c|cccc}
		\hline
		$k$ & $\gamma=1/4$ & $\gamma=1/2$ & $\gamma=1$ & $\gamma=2$ \\
		\hline
		1 & 0.089700 & 0.087034 & 0.083779 & 0.079455 \\
		2 & 0.276206 & 0.267648 & 0.257316 & 0.243714 \\
		3 & 0.520909 & 0.504326 & 0.484637 & 0.459002 \\
		4 & 0.780951 & 0.759126 & 0.732099 & 0.696298 \\
		5 & 0.970443 & 0.962031 & 0.946172 & 0.917377 \\
		\hline
	\end{tabular}
\end{table}
\begin{table}[htb!]
	\centering
	\caption{Zeros $\xi_{5,k}(\omega_t)$ of the Prabhakar-orthogonal quasi-polynomial for
		$s=\rho=\mu=\gamma=1/2$ and $t=1$, for negative values of $\omega$. The column $\omega=0$
		gives the zeros of the quasi-polynomial orthogonal with respect to the
		Riemann--Liouville integral.}
	\begin{tabular}{c|cccc}
		\hline
		$k$ & $\omega=-2$ & $\omega=-1$ & $\omega=-1/2$ & $\omega=0$ (RL) \\
		\hline
		1 & 0.106288 & 0.105673 & 0.105044 & 0.103947 \\
		2 & 0.329510 & 0.327506 & 0.325459 & 0.321900 \\
		3 & 0.605499 & 0.601911 & 0.598410 & 0.592564 \\
		4 & 0.849389 & 0.845435 & 0.842006 & 0.836757 \\
		5 & 0.984701 & 0.983285 & 0.982263 & 0.980877 \\
		\hline
	\end{tabular}
\end{table}
\begin{figure}[htb!]
	\centering
	\begin{minipage}[b]{0.48\textwidth}
		\includegraphics[width=\textwidth]{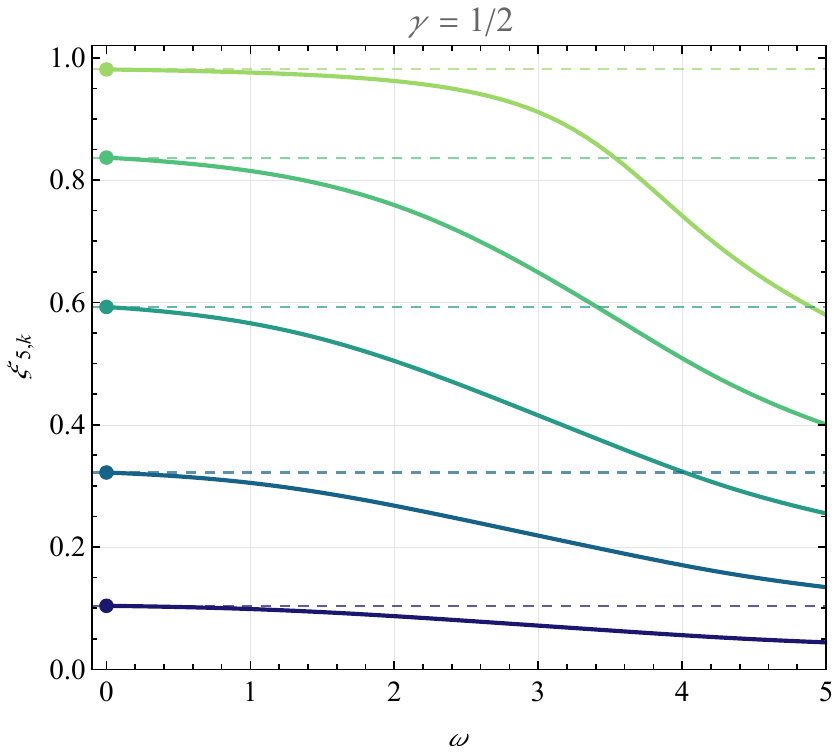}
		\caption{Zeros of the Prabhakar quasi-polynomial when $s=\rho=\mu=\gamma=1/2$ and $t=1$ and different values of $\omega$.}
	\end{minipage}
	\hfill
	\begin{minipage}[b]{0.48\textwidth}
		\includegraphics[width=\textwidth]{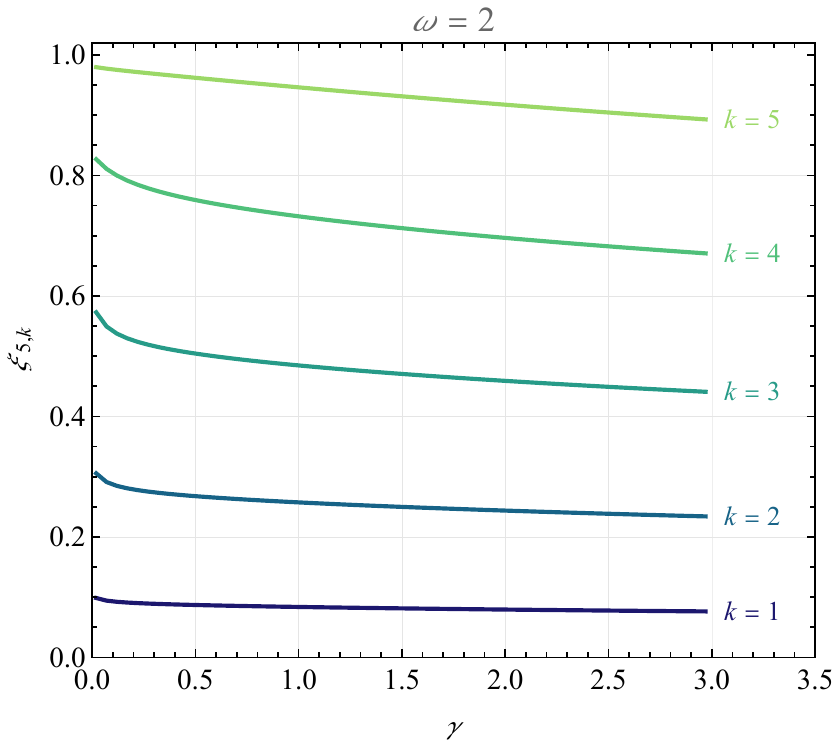}
		\caption{Zeros of the Prabhakar quasi-polynomial when $s=\rho=\mu=1/2, \omega=2$ and $t=1$ and different values of $\gamma$.}
	\end{minipage}
\end{figure}

In the next section, we provide the numerical illustrations to support the results that are obtained in this section.

\section{The Computation and Numerical Examples} \label{The Computation and Numerical Examples}
For $t>0$, the Gaussian rule is computed from the moments of
$w(\,\cdot\,;\omega_t)$, $\omega_t=\omega t^{\rho}$, in the following three steps.
\begin{enumerate}
\item Compute the moments
\begin{align*}
		m_k(\omega_t)=\Gamma(ks+1)\,E^{\gamma}_{\rho,\mu+ks+1}(\omega_t),
		\qquad k=0,1,\dots,2n-1,
\end{align*}
with the Mittag-Leffler function summed from its series in high-precision arithmetic.
\item Obtain the recurrence coefficients from the moments by the Chebyshev algorithm.
This step is ill-conditioned, so it is carried out with a proper  working precision.
\item Compute the nodes $\xi_{n,k}$ and weights $A_{n,k}$ from the eigenvalues and
	eigenvectors of the associated Jacobi matrix.
\end{enumerate}
The weight depends on $t$ through $\omega_t$, so these steps are repeated for each $t$.
All computations were done with the Mathematica package
\texttt{OrthogonalPolynomials}~\cite{Milovanovic_2004_ OrthogonalPolynomials}.
\begin{note}
	For the Riemann--Liouville integral, the choices $s=1/2$ and $s=1/4$ gave the most accurate results in \cite{G.V. Milovanovic_2021_Some orthogonal polynomials on,Rapaic_2014_ novel class of fractionally orthogonal quasi-polynomials}, and $s=1$ the least accurate. Hence for both examples in this section, we will take $s=1/2$ and $s=1/4$ and vary the Prabhakar parameters $\gamma$, $\omega$, $\rho$ and $\mu$.
\end{note}

\begin{example} \label{example1 of fractional prabhakar}	Consider the function \cite{Rapaic_2014_ novel class of fractionally orthogonal quasi-polynomials}
\begin{align*}
f(t) = e^{t}\operatorname{erfc}\!\left(\sqrt{t}\right), \qquad t \ge 0,
\end{align*}
where $\operatorname{erfc}$ is the complementary error function.\\
We have from \cite{R.L.Magin_2003_ Fractional Calculus in Bioengineering}
$E_{\frac12,1}(z) = e^{z^2}\operatorname{erfc}(-z)$, taking $z=-\sqrt{t}$ gives
\begin{align*}
e^{t}\operatorname{erfc}\!\left(\sqrt{t}\right)
			= E_{\frac12,1}\!\left(-\sqrt{t}\right)
			= \sum_{k=0}^{\infty} \frac{(-1)^k\, t^{k/2}}{\Gamma\!\left(\frac{k}{2}+1\right)} .
\end{align*}
Now Lemma \ref{Prabhakar fractional integral for polynomial} gives,
\begin{align*}
I^{\gamma}_{\rho,\mu,\omega;0+}
			\left[e^{t}\operatorname{erfc}\!\left(\sqrt{t}\right)\right]
			&= \sum_{k=0}^{\infty} \frac{(-1)^k}{\Gamma\!\left(\frac{k}{2}+1\right)}\,
			\Gamma\!\left(\tfrac{k}{2}+1\right) t^{\mu+\frac{k}{2}}\,
			E^{\gamma}_{\rho,\mu+\frac{k}{2}+1}\!\left(\omega t^{\rho}\right) \notag\\
			&= \sum_{k=0}^{\infty} (-1)^k\, t^{\mu+\frac{k}{2}}\,
			E^{\gamma}_{\rho,\mu+\frac{k}{2}+1}\!\left(\omega t^{\rho}\right),
\end{align*}
which is the exact solution.
\end{example}
\begin{table}[htb!]
	\centering
	\small
	\caption{Relative errors of Example \ref{example1 of fractional prabhakar} at $t=1$, with $s=1/2$, $\mu=1/2$,
		$\rho=1/2$ and $\omega=2$.} \label{tab:ex1_gamma_w2}
	\begin{tabular}{@{}c ccccc@{}}
		\toprule
		$n$ & $\gamma=0$ (RL) & $\gamma=1/4$ & $\gamma=1/2$ & $\gamma=1$ & $\gamma=2$ \\
		\midrule
		5  & $1.05\times10^{-9}$  & $1.56\times10^{-9}$  & $1.43\times10^{-9}$  & $1.19\times10^{-9}$  & $8.77\times10^{-10}$ \\
		10 & $1.39\times10^{-20}$ & $2.00\times10^{-20}$ & $1.82\times10^{-20}$ & $1.52\times10^{-20}$ & $1.12\times10^{-20}$ \\
		15 & $1.87\times10^{-32}$ & $2.65\times10^{-32}$ & $2.40\times10^{-32}$ & $1.99\times10^{-32}$ & $1.45\times10^{-32}$ \\
		20 & $5.37\times10^{-45}$ & $7.54\times10^{-45}$ & $6.80\times10^{-45}$ & $5.62\times10^{-45}$ & $4.09\times10^{-45}$ \\
		\bottomrule
	\end{tabular}
\end{table}
\begin{table}[htb!]
	\centering
	\small
	\caption{Relative errors of the proposed rule for
		 Example \ref{example1 of fractional prabhakar} at $t=1$, with $s=1/2$, $\mu=1/2$,
		$\rho=1/2$ and $\omega=5$.}
\label{tab:ex1_gamma_w5}
	\begin{tabular}{@{}c ccccc@{}}
		\toprule
		$n$ & $\gamma=0$ (RL) & $\gamma=1/4$ & $\gamma=1/2$ & $\gamma=1$ & $\gamma=2$ \\
		\midrule
		5  & $1.05\times10^{-9}$  & $1.18\times10^{-11}$ & $1.09\times10^{-11}$ & $9.52\times10^{-12}$ & $7.55\times10^{-12}$ \\
		10 & $1.39\times10^{-20}$ & $1.05\times10^{-22}$ & $7.88\times10^{-23}$ & $5.16\times10^{-23}$ & $2.82\times10^{-23}$ \\
		15 & $1.87\times10^{-32}$ & $1.24\times10^{-34}$ & $9.66\times10^{-35}$ & $6.40\times10^{-35}$ & $3.20\times10^{-35}$ \\
		20 & $5.37\times10^{-45}$ & $3.30\times10^{-47}$ & $2.56\times10^{-47}$ & $1.70\times10^{-47}$ & $8.54\times10^{-48}$ \\
		\bottomrule
	\end{tabular}
\end{table}

\begin{table}[htb!]
	\centering
	\small
	\caption{Relative errors of the proposed rule for
		 Example \ref{example1 of fractional prabhakar} at $t=1$, with $s=1/2$, $\mu=1/2$,
		$\rho=1/2$ and $\gamma=1/2$, for several values of $\omega$.}
	\label{tab:ex1_omega}
	\begin{tabular}{@{}c cccccc@{}}
		\toprule
		$n$ & $\omega=-2$ & $\omega=-1$ & $\omega=0$ (RL) & $\omega=1$ & $\omega=2$ & $\omega=5$ \\
		\midrule
		5  & $8.51\times10^{-10}$ & $9.13\times10^{-10}$ & $1.05\times10^{-9}$  & $1.35\times10^{-9}$  & $1.43\times10^{-9}$  & $1.09\times10^{-11}$ \\
		10 & $1.13\times10^{-20}$ & $1.22\times10^{-20}$ & $1.39\times10^{-20}$ & $1.76\times10^{-20}$ & $1.82\times10^{-20}$ & $7.88\times10^{-23}$ \\
		15 & $1.53\times10^{-32}$ & $1.64\times10^{-32}$ & $1.87\times10^{-32}$ & $2.36\times10^{-32}$ & $2.40\times10^{-32}$ & $9.66\times10^{-35}$ \\
		20 & $4.41\times10^{-45}$ & $4.72\times10^{-45}$ & $5.37\times10^{-45}$ & $6.75\times10^{-45}$ & $6.80\times10^{-45}$ & $2.56\times10^{-47}$ \\
		\bottomrule
	\end{tabular}
\end{table}

\begin{figure}[htb!]
	\centering
	\begin{minipage}[b]{0.48\textwidth}
		\includegraphics[width=\textwidth]{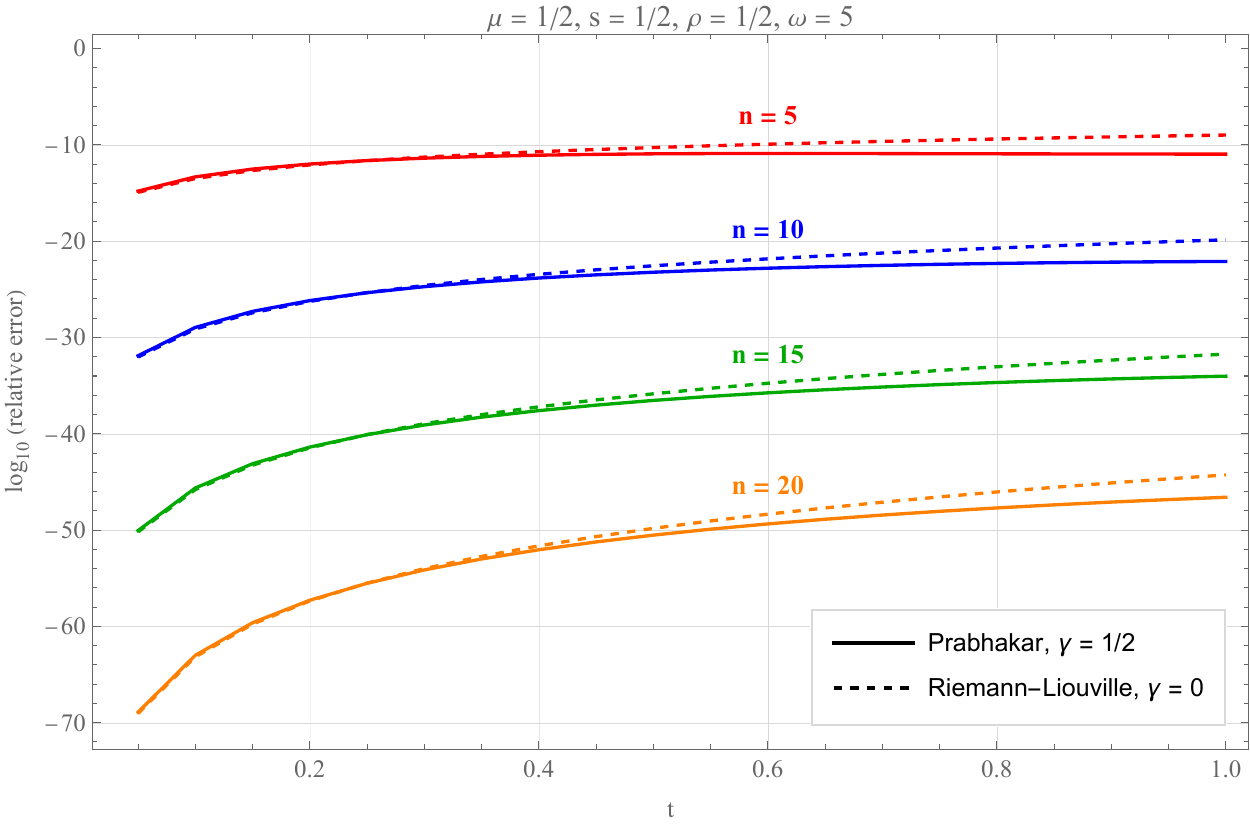}
		\caption{Relative error for Ex.\ref{example1 of fractional prabhakar}}
		\label{fig_ex1_relerr_s05}
	\end{minipage}
	\hfill
	\begin{minipage}[b]{0.48\textwidth}
		\includegraphics[width=\textwidth]{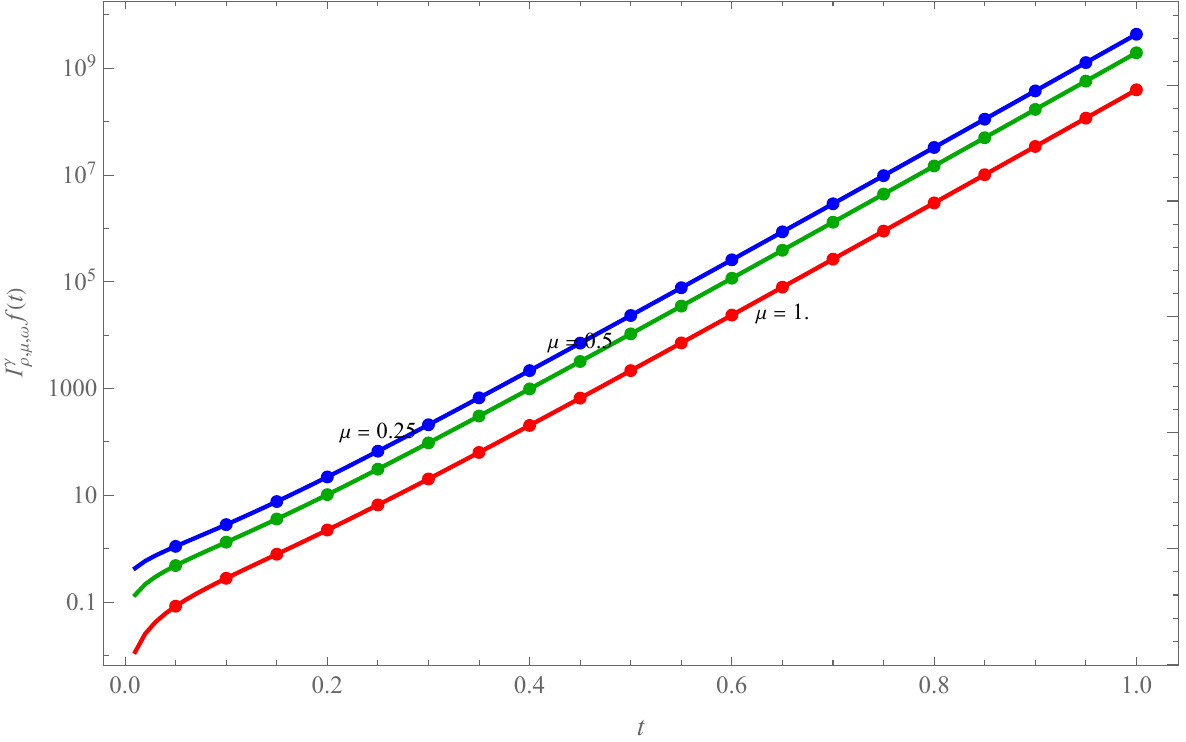}
		\caption{Prabhakar integral for Ex.\ref{example1 of fractional prabhakar} with different values of $\mu$}
		\label{fig_ex1_integral_s05}
	\end{minipage}
\end{figure}

\begin{figure}[htb!]
	\centering
	\begin{minipage}[b]{0.48\textwidth}
		\includegraphics[width=\textwidth]{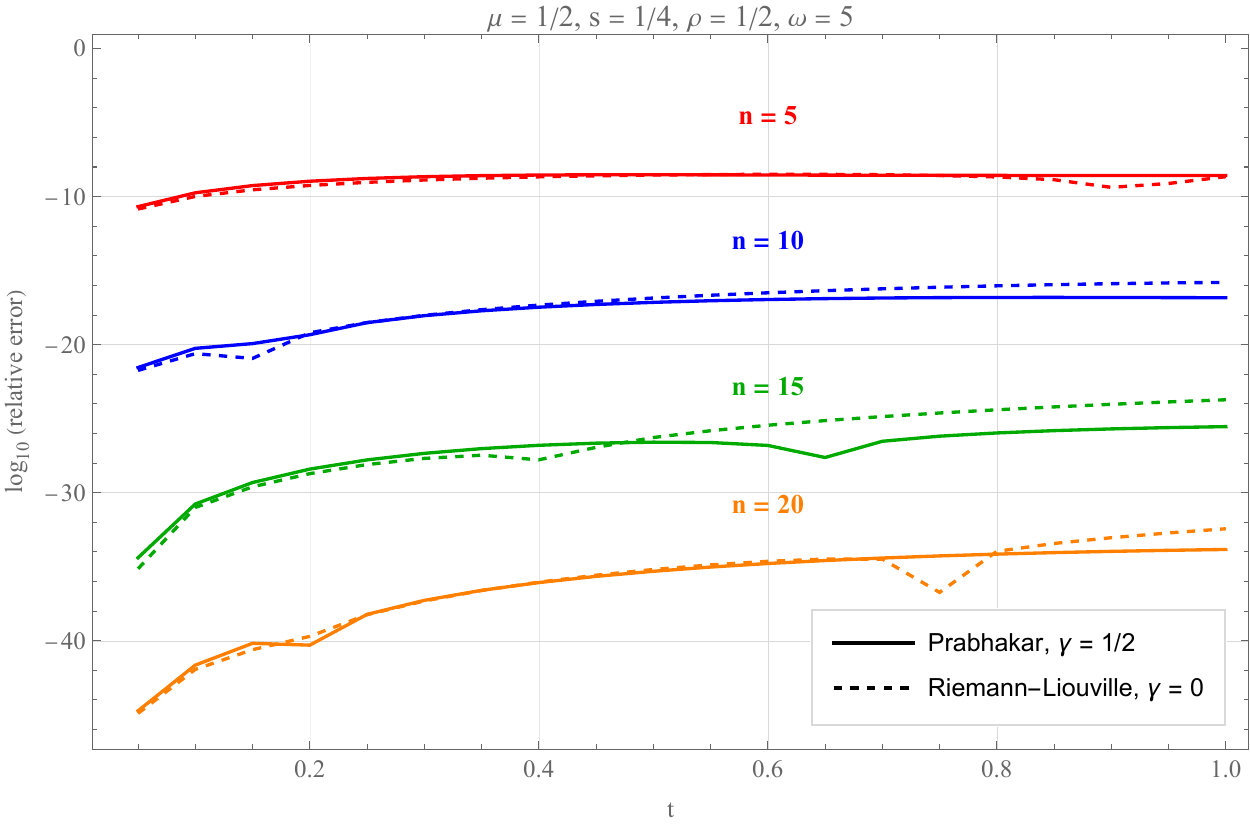}
		\caption{Relative error for Ex.\ref{example1 of fractional prabhakar}}
		\label{fig_ex1_relerr_s025}
	\end{minipage}
	\hfill
	\begin{minipage}[b]{0.48\textwidth}
		\includegraphics[width=\textwidth]{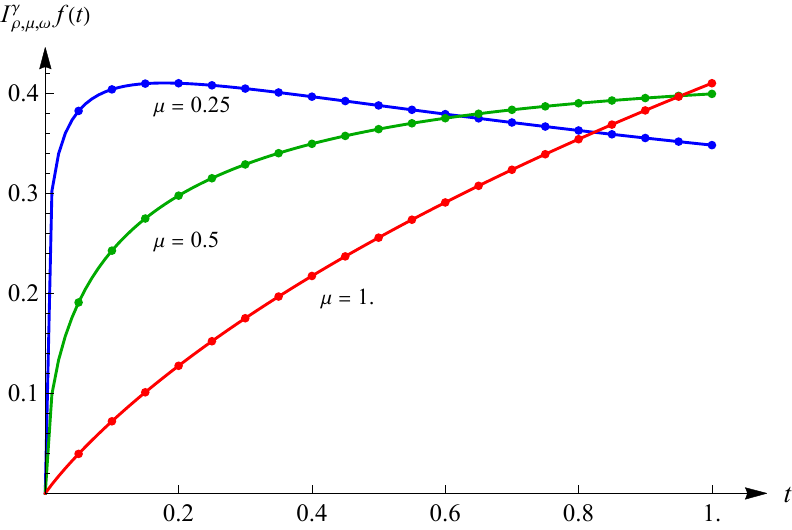}
		\caption{Prabhakar integral for Ex.\ref{example1 of fractional prabhakar} with different values of $\mu$}
		\label{fig_ex1_integral_s025}
	\end{minipage}

\end{figure}

\noindent{\textbf{\textcolor{black}{Observation.}}}
From Table \ref{tab:ex1_gamma_w2} we can see that when we apply our proposed method with $s=1/2$, $\mu=1/2$, $\rho=1/2$ and $\omega=2$ for different values of $\gamma$, we get an accurate approximation for a small number of nodes $n$, and the Prabhakar and Riemann--Liouville approximations have almost the same accuracy. In Table~\ref{tab:ex1_gamma_w5}, when we increase $\omega$ to $5$, the Prabhakar approximation provides about two orders of magnitude more accurate than the Riemann--Liouville one. For Table~\ref{tab:ex1_omega} we take $s=1/2$, $\mu=1/2$, $\rho=1/2$ and $\gamma=1/2$ at $t=1$ for different values of $\omega$. For negative values of $\omega$ the accuracy of both is almost the same, and for $\omega=1,2$ it is slightly lower than the Riemann--Liouville case, and for $\omega=5$ the Prabhakar integral is about two orders of magnitude more accurate. Since the weight function changes with $t$, figures \ref{fig_ex1_relerr_s05} and~\ref{fig_ex1_relerr_s025} show the relative error for different numbers of nodes $n$, and they show that the method gives a good approximation, especially when $t$ is close to $0$.

Figure \ref{fig_ex1_integral_s05} and Figure \ref{fig_ex1_integral_s025} show the Prabhakar integral with $\gamma=\rho=s=1/2$, $\omega=5$ and $\mu=1/4,1/2,1$ (logarithmic scale), and the Prabhakar integral with $\gamma=\rho=1/2$, $s=1/4$, $\omega=-1$ and $\mu=1/4,1/2,1$, respectively. Lines are exhibiting the exact values, and dots are the Gauss rule with $n=5$ nodes at $t=\nu/20$, $\nu=1,\dots,20$.

\begin{example} \label{example2 of fractional prabhakar}
Let $f(t) = J_{1/2}(t)$, the Bessel function of the first kind of order $1/2$; with the series representation
\begin{align}
		J_{1/2}(t)
		= \sum_{k=0}^{\infty} \frac{(-1)^k}{k!\,\Gamma\!\left(k+\frac32\right)}
		\left(\frac{t}{2}\right)^{2k+\frac12}.
\end{align}
To find the exact solution, Lemma \ref{Prabhakar fractional integral for polynomial} gives,
\begin{align*}
I^{\gamma}_{\rho,\mu,\omega;0+} J_{1/2}(t)
		= \sum_{k=0}^{\infty}
		\frac{(-1)^k\, \Gamma\!\left(2k+\frac32\right)}
		{2^{2k+\frac12}\, k!\, \Gamma\!\left(k+\frac32\right)}\,
		t^{\mu+2k+\frac12}\,
		E^{\gamma}_{\rho,\mu+2k+\frac32}\!\left(\omega t^{\rho}\right).
\end{align*}
\end{example}

\begin{table}[htbp]
	\centering
	\caption{Relative error of the $n$-point Gaussian rule for the Example \ref{example2 of fractional prabhakar} at $t=1$, for several values of $\gamma$ ($\rho=s=\mu=1/2$, $\omega=2$).}
	\label{tab:ex2_gamma_w2}
	\begin{tabular}{@{}c ccccc@{}}
		\toprule
		$n$ & $\gamma=0$ & $\gamma=1/4$ & $\gamma=1/2$ & $\gamma=1$ & $\gamma=2$ \\
		\midrule
		5  & $8.79\times10^{-9}$  & $1.62\times10^{-8}$  & $1.56\times10^{-8}$  & $1.32\times10^{-8}$  & $9.32\times10^{-9}$  \\
		10 & $9.70\times10^{-20}$ & $1.23\times10^{-19}$ & $1.01\times10^{-19}$ & $6.51\times10^{-20}$ & $2.38\times10^{-20}$ \\
		15 & $9.74\times10^{-31}$ & $2.11\times10^{-30}$ & $2.14\times10^{-30}$ & $1.96\times10^{-30}$ & $1.55\times10^{-30}$ \\
		20 & $8.16\times10^{-43}$ & $1.62\times10^{-42}$ & $1.60\times10^{-42}$ & $1.41\times10^{-42}$ & $1.08\times10^{-42}$ \\
		\bottomrule
	\end{tabular}
\end{table}

\begin{table}[htbp]
	\centering
	\caption{Relative error of the $n$-point Gaussian rule for Example \ref{example2 of fractional prabhakar} at $t=1$, for several values of $\gamma$ ($\rho=s=\mu=1/2$, $\omega=5\,$).}
	\label{tab:ex2_gamma_w5}
	\begin{tabular}{@{}c ccccc@{}}
		\toprule
		$n$ & $\gamma=0$ & $\gamma=1/4$ & $\gamma=1/2$ & $\gamma=1$ & $\gamma=2$ \\
		\midrule
		5  & $8.79\times10^{-9}$  & $3.96\times10^{-11}$ & $3.54\times10^{-11}$ & $2.92\times10^{-11}$ & $2.13\times10^{-11}$ \\
		10 & $9.70\times10^{-20}$ & $2.00\times10^{-21}$ & $1.52\times10^{-21}$ & $9.96\times10^{-22}$ & $5.43\times10^{-22}$ \\
		15 & $9.74\times10^{-31}$ & $1.66\times10^{-32}$ & $1.24\times10^{-32}$ & $7.75\times10^{-33}$ & $3.51\times10^{-33}$ \\
		20 & $8.16\times10^{-43}$ & $7.20\times10^{-45}$ & $5.25\times10^{-45}$ & $3.16\times10^{-45}$ & $1.33\times10^{-45}$ \\
		\bottomrule
	\end{tabular}
\end{table}
\begin{table}[htbp]
	\centering
	\caption{Relative error of the $n$-point Gaussian rule for the Example \ref{example2 of fractional prabhakar} at $t=1$, for several values of $\omega$ ($\rho=s=\mu=\gamma=1/2$).}
	\label{tab:ex2_omega}
	\begin{tabular}{@{}c cccccc@{}}
		\toprule
		$n$ & $\omega=-2$ & $\omega=-1$ & $\omega=0$ & $\omega=1$ & $\omega=2$ & $\omega=5$ \\
		\midrule
		5  & $6.93\times10^{-9}$  & $7.51\times10^{-9}$  & $8.79\times10^{-9}$  & $1.21\times10^{-8}$  & $1.56\times10^{-8}$  & $3.54\times10^{-11}$ \\
		10 & $8.08\times10^{-20}$ & $8.62\times10^{-20}$ & $9.70\times10^{-20}$ & $1.18\times10^{-19}$ & $1.01\times10^{-19}$ & $1.52\times10^{-21}$ \\
		15 & $7.43\times10^{-31}$ & $8.13\times10^{-31}$ & $9.74\times10^{-31}$ & $1.42\times10^{-30}$ & $2.14\times10^{-30}$ & $1.24\times10^{-32}$ \\
		20 & $6.34\times10^{-43}$ & $6.90\times10^{-43}$ & $8.16\times10^{-43}$ & $1.15\times10^{-42}$ & $1.60\times10^{-42}$ & $5.25\times10^{-45}$ \\
		\bottomrule
	\end{tabular}
\end{table}
\begin{figure}[htb!]
	\centering
	\begin{minipage}[b]{0.48\textwidth}
		\includegraphics[width=\textwidth]{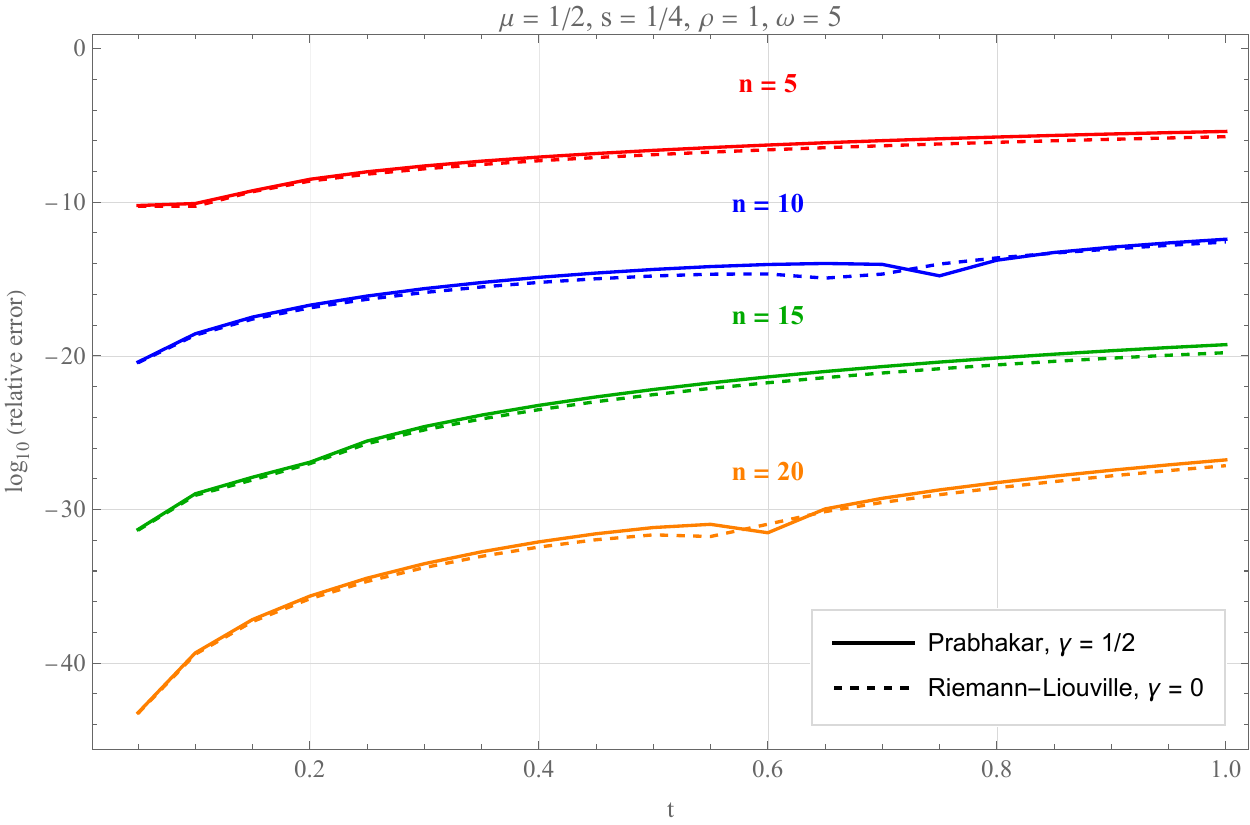}
		\caption{Relative error for Ex.\ref{example2 of fractional prabhakar}}
		\label{fig_ex2_relerr_s025}
	\end{minipage}
	\hfill
	\begin{minipage}[b]{0.48\textwidth}
		\includegraphics[width=\textwidth]{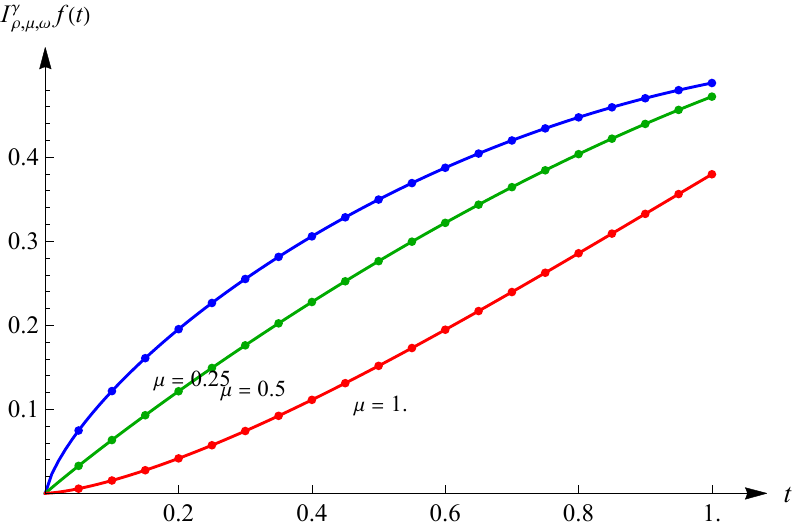}
		\caption{Prabhakar integral for Ex.\ref{example2 of fractional prabhakar} with different values of $\mu$.}
		\label{fig_ex2_integral_s025}
	\end{minipage}
\end{figure}
\begin{figure}[htb!]
	\centering
	\begin{minipage}[b]{0.48\textwidth}
		\includegraphics[width=\textwidth]{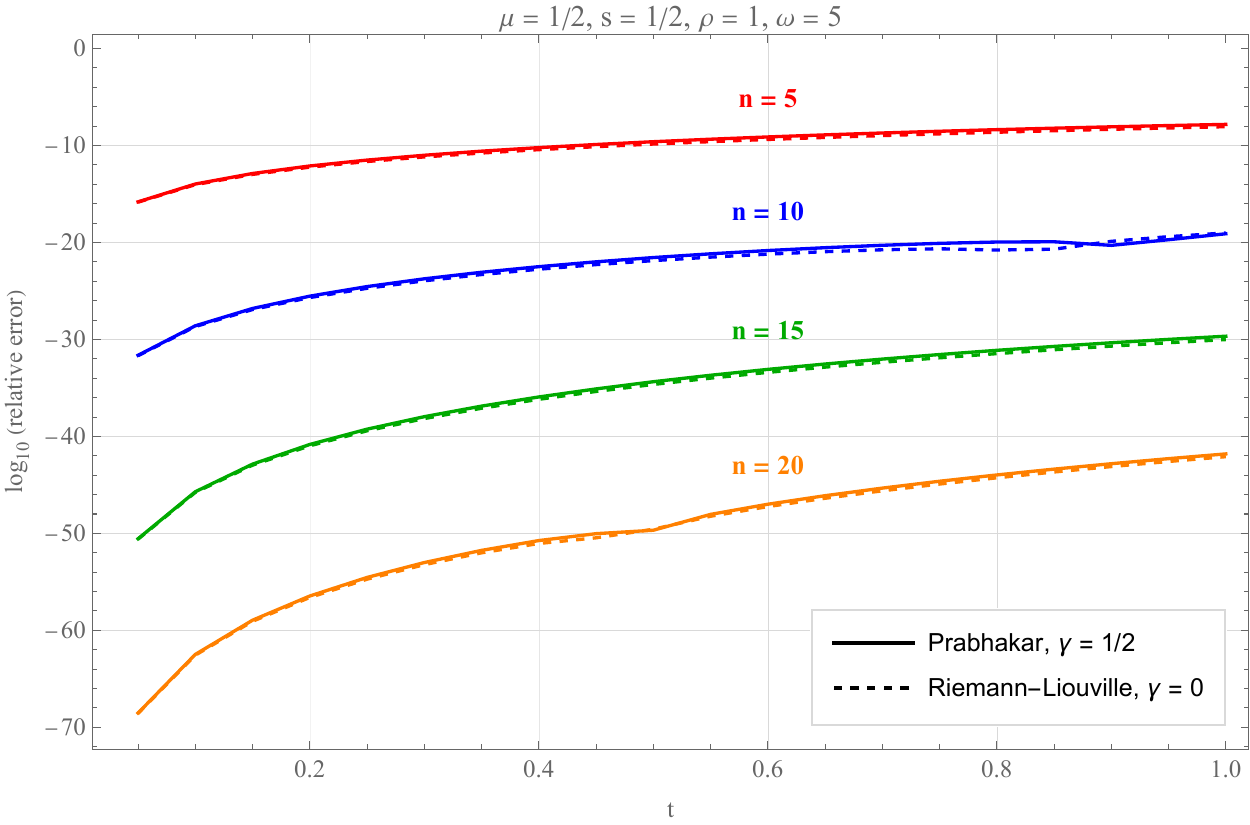}
		\caption{Relative error for Ex.\ref{example2 of fractional prabhakar}}
		\label{fig_ex2_relerr_s05}
	\end{minipage}
	\hfill
	\begin{minipage}[b]{0.50\textwidth}
		\includegraphics[width=\textwidth]{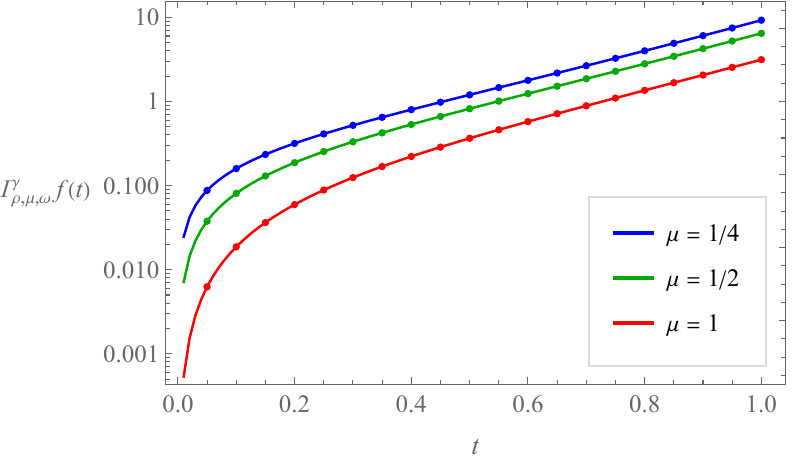}
		\caption{Prabhakar integral for Ex.\ref{example2 of fractional prabhakar} with different values of $\mu$.}
		\label{fig_ex2_integral_s05}
	\end{minipage}
\end{figure}
\noindent{\textbf{\textcolor{black}{Observation.}}}
We tested Example \ref{example2 of fractional prabhakar} in the same way as Example~\ref{example1 of fractional prabhakar}, and the results follow a similar pattern. In Table \ref{tab:ex2_gamma_w2}, with $s=\mu=\rho=1/2$ and $\omega=2$, the errors for all values of $\gamma$ stay of the same order as in the Riemann--Liouville case $\gamma=0$. They are slightly larger for small $\gamma$, and for $\gamma=1,2$ they become slightly smaller at $n=10$. When $\omega$ is increased to $5$ in Table~\ref{tab:ex2_gamma_w5}, the Prabhakar rule is again about two orders of magnitude more accurate than the Riemann--Liouville one, and its error decreases as $\gamma$ grows. Table~\ref{tab:ex2_omega} fixes $\gamma=1/2$ and varies $\omega$. For $\omega=-2,-1$ the errors are slightly smaller than for $\omega=0$, for $\omega=1,2$ they are slightly larger, and for $\omega=5$ they drop by about two orders of magnitude, as tabulated in Table~\ref{tab:ex2_omega}.

Figures~\ref{fig_ex2_relerr_s025} and~\ref{fig_ex2_relerr_s05} show the relative error as a function of $t$ for $\mu=1/2$, $\rho=1$, $\omega=5$, with $s=1/4$ and $s=1/2$, respectively. The Prabhakar and Riemann--Liouville curves almost coincide, and in both cases the error is smallest near $t=0$ and grows slowly with $t$. Here the choice $s=1/2$ gives a clearly smaller error than $s=1/4$. Figures~\ref{fig_ex2_integral_s025} and~\ref{fig_ex2_integral_s05} (the latter on a logarithmic scale) show the Prabhakar integral of $J_{1/2}$ for $\mu=1/4,1/2,1$. The lines are the exact values, and the dots, computed by the Gauss rule with $n=5$ nodes at $t=\nu/20$, $\nu=1,\dots,20$, lie on them.
\section{Conclusion}

In this paper we constructed a class of quasi-polynomials orthogonal with respect to the Prabhakar fractional integral and used them to build a Gaussian quadrature rule for this operator. We have shown that the family exists and that its zeros are real, simple and lie inside the interval of integration, under conditions on the parameters that keep the kernel positive. The zeros of the quasi-polynomials, and hence the quadrature nodes, move monotonically with the kernel parameters, for $\omega \ge 0$ and $\gamma > 0$ they decrease strictly as $\omega$ or $\gamma$ increases, so the Prabhakar nodes lie to the left of the Riemann–Liouville nodes for $\omega>0$. The nodes and weights are computed effectively from closed-form moments, and the Riemann--Liouville construction appears as a special case. Unlike the Riemann--Liouville case, the weight function depends on the upper limit of integration, so the rule has to be recomputed for each point. We also derived error estimates for the method.

We tested the method on two examples and varied all the parameters of the Prabhakar operator. In every case the rule gave a very accurate approximation with only a small number of nodes, and the error decreased rapidly as more nodes were added. For some parameter values the Prabhakar rule was as accurate as in the Riemann--Liouville case, and for others it was noticeably more accurate.

The approach can be extended from the Prabhakar integral to Prabhakar-type fractional derivatives. Such formulas would give a basis for numerical methods for fractional differential equations with Prabhakar-type operators, and for simulating and identifying the systems these equations describe. Another direction is to construct quasi-polynomials orthogonal with respect to fractional operators with more general kernels.

\noindent
{\bf{\underline{Corresponding Author}}}.
A. Swaminathan, Department of Mathematics, IIT Roorkee, Roorkee, 247 667, India, Email: a.swaminathan@ma.iitr.ac.in

\noindent
{\bf{\underline{Ethical Approval}}}. No such approval is required as this work does not involve any such human and/or animal studies.

\noindent
{\bf{\underline{Data Availability}}}. Data sharing not applicable to this article as no datasets were generated or analysed during the current study.

\noindent
{\bf{\underline{Conflict of Interest}}}. There is no conflict of interest related to this manuscript.

\noindent
{\bf{\underline{Funding}}}. There are no funding support available for this manuscript.

\noindent
{\bf{\underline{Competing Interest}}}. The authors have no relevant financial or non-financial interests to disclose.

\noindent
{\bf{\underline{Authors contribution}}}. All authors contributed equally. All authors read and approved the final manuscript.

\end{document}